\documentclass[12pt,dvipsnames,reqno]{amsart}
\usepackage{amsmath, amsthm, amscd, amsfonts, amssymb, mathabx, bbm,  tikz, enumitem, etoolbox, mathtools}
    \mathtoolsset{showonlyrefs}
        \makeatletter
            \def\l@section{\@tocline{1}{0pt}{0pt}{2pc}{\bfseries}}
            \def\l@subsection{\@tocline{2}{0pt}{2pc}{0pt}{}}
        \makeatother
\usepackage[margin=1in]{geometry}
    \allowdisplaybreaks
    
\usepackage[alphabetic]{amsrefs}
    \makeatletter
    \def\bibtex@style{amsrn}
    \makeatother
\usepackage[bookmarksnumbered, colorlinks, plainpages]{hyperref}
    \hypersetup{colorlinks=true, linkcolor=MidnightBlue, citecolor=MidnightBlue, filecolor=MidnightBlue, urlcolor=MidnightBlue}

\numberwithin{equation}{section}
\newtheorem{thm}[equation]{Theorem}
\newtheorem{lemma}[equation]{Lemma}

\newtheorem{crlr}[equation]{Corollary}
\theoremstyle{definition}
\newtheorem{defin}[equation]{Definition}

\theoremstyle{remark}
\newtheorem{rmk}[equation]{Remark}

\newcommand{\one}{\mathbbm{1}}
\renewcommand{\hat}{\widehat}

\begin{document}
\title[Riesz and Logarithmic Energy on Compact Submanifolds]{Asymptotics for Riesz and Logarithmic Energy on Compact Submanifolds}

\author[C. Beltr\'an]{Carlos Beltr\'an}
    \address{\textnormal{\textbf{C. Beltr\'an}} \newline 
        Departamento de Matem\'aticas, Estad\'istica y Computaci\'on, Universid\'ad de Cantabr\'ia, Santander, Spain}
    \email {beltranc@unican.es}
\author[C. Giannitsi]{Christina Giannitsi}
    \address{\textnormal{\textbf{C. Giannitsi}} \newline 
        Department of Mathematics, Virginia Polytechnic Institute and State University, Blacksburg, VA, USA}
    \email {cgiannitsi@vt.edu}
\author[D. P. Hardin]{Douglas P. Hardin}
    \address{\textnormal{\textbf{D. P. Hardin}} \newline 
        Department of Mathematics, Vanderbilt University, Nashville, TN, USA}
    \email {doug.hardin@vanderbilt.edu}
\author[R. W. Matzke]{Ryan W. Matzke}
    \address{\textnormal{\textbf{R. W. Matzke}} \newline 
        Department of Mathematics, Applied Mathematics, and Statistics, Case Western Reserve University, Cleveland, OH, USA}
    \email {rwm106@case.edu}
    
\begin{abstract}	
     We identify the second--order term in the asymptotic expansion of the Riesz and logarithmic energy for any compact homogeneous Riemannian submanifold of the affine space in the integrable case. We also prove that the equilibrium measure in the homogeneous case is the uniform distribution. This extends results previously known only for $2$--point homogeneous manifolds. Our upper bounds are valid without the homogeneity assumption.
\end{abstract}


\maketitle
\tableofcontents

\section{Introduction and Statement of Main Result}
In this paper we deal with the classical problem of distributing points on a given compact set, a question naturally arising in approximation theory, potential theory, and numerical integration among other branches of Mathematics.

A standard way to obtain well-distributed points is to minimize some interaction energy or potential (which we may think of as some sort of electrostatic repulsion among equally charged particles), see \cite{BorHS19} for a general account of this approach. 

There exist dozens of articles studying the distribution of minimal energy points in the sphere and other manifolds. We do not intend to give a comprehensive list here, but we mention some works that appeared after \cite{BorHS19}, such as the study of equilibrium measures on
general compact metric spaces \cite{BilMV22}, the construction of specific low--energy sequences in different spaces \cites{AndDGMS23, BelEL23, DeLM25, EtaL26, BilKMS26, Bra24, Ste26, BelMO26}, and the refinement of lower bounds \cite{Mar25}.

The most standard interaction potentials are Riesz kernels, that simply consist of a power of the Euclidean distance. The Riesz $s$--energy of a finite set of points $z_1,\ldots,z_N$ in $\mathbb R^d$ is
\begin{equation}\label{eq:Esintro}
E_s(z_1,\ldots,z_N)=\sum_{i\neq j}\frac{1}{s \|z_i-z_j\|^s},
\end{equation}
and the task is to minimize it . The case $s=0$ is classically identified with the logarithmic energy:
\[
E_0(z_1,\ldots,z_N)=-\sum_{i\neq j}\log{ (\|z_i-z_j\|)}.
\]
Let $M\subset\mathbb R^d$ be a compact $D$-dimensional submanifold and let	
$$\mathcal E_s(M,N)= \min_{z_1,\ldots,z_N\in M} E_s(z_1,\ldots,z_N). $$

We will center our attention in the case  $-2<s<D$. {As we will see below, the lower bound $-2<s$ guarantees the conditional strict positive definiteness of the kernel.}
{On the other hand, the upper bound $s<D$ implies that the} kernel is integrable with respect to the	volume measure, meaning that the following quantity (the continuous energy) is finite:
\[
I_s(\sigma)=\iint_{x,y\in M} \frac1{s \|x-y\|^s}\,d\sigma(x)\,d\sigma(y).
\]Here, $\sigma$ denotes the normalized volume measure on $M$ induced by its submanifold structure,
and if $s=0$ the integrand is changed to $-\log (\|x-y\|)$. 

One can wonder if $\sigma$ is the measure that attains a smallest value for the continuous energy. It turns out that this is not always the case \cite{BorHS19}*{Sec. {4.7}}, so one defines the equilibrium measure of $M$ as the one (if unique) that minimizes $I_s$ among all possible probability measures $\mu$:
\[
\mu_s=\mathrm{argmin}(I_s(\mu)),\quad I_s(\mu)=\iint_{x,y\in M} \frac1{s \|x-y\|^s}\,d\mu(x)\,d\mu(y).
\]
Again, in the case $s=0$ the integrand is changed to $-\log\|x-y\|$.

In the regime $-2<s<D$, it turns out that the first-order behavior of $\mathcal E_s(M,N)$ is governed by the
	continuous energy problem, see \cite{BorHS19}*{Theorem 4.2.2}:
	\begin{equation}\label{eq:EsMN}
	\mathcal E_s(M,N)=I_s(\mu_s)N^2+o(N^2).
	\end{equation}
The leading term in this last formula describes the macroscopic distribution of the points, but does not give any clue on their local arrangement. For example, if $N$ points are chosen independently and uniformly on the unit $2$--sphere, whose equilibrium measure is the uniform distribution $\sigma$ on that set, their expected energy is already of the form \eqref{eq:EsMN}, although there is no repulsion among these randomly chosen points. On the sphere $\mathbb S^{D}\subseteq \mathbb R^d$, with $D=d-1$, it is known (see
\cite{BorHS19}*{Theorems 5.7.2, 6.4.5, 6.4.6, 6.4.7, and 6.5.11, and Remark 2.3.5}) that
{
\begin{equation}
\mathcal E_s(\mathbb S^D,N)=
\begin{cases}
I_s(\sigma)N^2+O(N^{1+s/D}), & s\neq 0,\\
I_0(\sigma)N^2-\frac1DN\log N+O(N), & s=0.
\end{cases}
\label{eq:esfera}
\end{equation}
}
This result follows from many works: \cite{Ale72}*{Proposition 1.1}, \cite{Bra06}*{Theorem 1.2}, \cite{Bra08}*{Theorem 1.2}, \cite{BraHS09}*{Theorem 1.1}, \cite{CohK07}*{Theorem 1.2}, \cite{KuiS98}*{Theorem 1}, \cite{RakSZ94}*{Corollary 2.6}, \cite{Sto73}*{Theorem 1}, \cite{Wag89}, \cite{Wag90}*{Theorem 2}, and \cite{Wag92}*{Theorems B and C}.

This result has been extended to compact connected $2$--point homogeneous spaces for $s \geq 0$ in \cite{AndDGMS23}. The only such spaces are the spheres the real, complex and quaternionic projective spaces, and the Cayley plane \cite{Wan52}.

The purpose of this paper is to extend \eqref{eq:esfera} to the broader class of compact homogeneous Riemannian submanifolds of $\mathbb R^d$. Recall that a homogeneous Riemannian manifold $M$ is a Riemannian manifold such that for any two points $x,y\in M$ there exists an isometry of $M$ sending $x$ to $y$. This covers the already known cases of spheres and projective spaces, but also other classical objects such as Grassmannians or Stiefel manifolds, see Appendix \ref{appendix:list}. 

Our main result is as follows:

\begin{thm}\label{thm:Riesz second order asymptotics}
Suppose $M$ is a compact, homogeneous  Riemannian $D$-submanifold of $\mathbb{R}^d$, for some $D\geq 2$.
There exist constants $C_1\geq C_2>0$ such that for $N$ sufficiently large,
\begin{align}
-C_1 N^{1 + s/D} & \leq \mathcal{E}_s(M, N) - I_s(\sigma) N^2 \leq - C_2 N^{1 + s/D}, 
    && \text{ if } 0<s<D,
\\
C_2 N^{1 + s/D} & \leq \mathcal{E}_s(M, N) - I_s(\sigma) N^2 \leq C_1 N^{1 + s/D}, 
    && \text{ if } -2 < s < 0,
\end{align}
and 
\begin{align}
- \frac{1}{D} N \log(N) - C_1 N & \leq \mathcal{E}_0(M, N) - I_0(\sigma) N^2 \leq  - \frac{1}{D} N \log(N) + C_2 N
\end{align}
Moreover, the upper bounds in the three displayed formulas also hold without the homogeneity assumption.
\end{thm}
\begin{rmk}
    For the lower bound, {our proof requires that the manifold $M$ is} homogeneous as a submanifold of $\mathbb R^d$, that is {\it extrinsically homogeneous}, see Section \ref{sec:EHM}.
\end{rmk}
\begin{rmk}
    This result holds for $D =1$ as well if $s \geq -1$ or $M$ is connected. In the case that $M$ is disconnected and $-2 < s <-1$, the upper bound is a constant.
\end{rmk}
\begin{rmk}
    The main interest of the result is when $\sigma$ is the optimal measure, that is, when it coincides with $\mu_s$. This is always the case if $M$ is homogeneous, see Lemma \ref{lem:CPD sigma minimizes} below.
\end{rmk}
\begin{rmk}
   This result extends the results of \cite{AndDGMS23} for compact connected two-point homogeneous spaces to the range $-2 < s < 0$. The proof, given in \S \ref{sec:mainproof}, shows that {previous} methods used to prove the lower bound for $0 \leq s <D$ for $\Omega = \mathbb{S}^D$ can be extended to prove the lower bound for $-2 < s < 0$. The only previously known proof for the lower bound for this range was given in \cite{Wag90}*{Theorem 2}.
\end{rmk}
\begin{rmk}
Properties of minimizing distributions of $E_s$ for $s \geq \dim(\Omega)$ were studied in \cites{BorHS08, BorHS14, BraHS09, CheHS21, CohK07, HarS05, KuiS98, MarMRS04}. The equilibrium measures for $s \leq -2$ were studied in \cites{Bjo56, BilMN26}.
\end{rmk}
	The paper is organized as follows. In \S \ref{sec:background}, we begin by recalling the needed facts about Riesz
	energies, homogeneous spaces, and equivariant embeddings. In \S\ref{sec:minimizer}, we prove that
	the invariant measure minimizes the continuous Riesz and logarithmic energies in extrinsically homogeneous Riemannian manifolds. After this,
	we establish the Ahlfors-regularity of compact submanifolds of $\mathbb R^d$ and we prove the upper bounds by
	jittered sampling without using the hypotheses of homogeneity. This is done in \S\ref{sec:regularity}. The lower bounds and the proof of the main theorem are given
	in sections \S\ref{sec:lowerbd} and \S\ref{sec:mainproof}, respectively. 

\section{Background and Definitions} \label{sec:background}

\subsection{Energy}
For a compact metric measure space $(\Omega, \varrho, \mu)$ and any lower semi-continuous, symmetric kernel $K: \Omega \times \Omega \rightarrow (-\infty, \infty]$, we define the discrete energy of an $N$ point configuration $ \omega_N = \{z_1, ..., z_N\} \subset \Omega$ to be
\begin{equation}
E_K(\omega_N ) = \sum_{i \neq j} K(z_i, z_j)
\end{equation}
and the minimal energy over $N$-point sets as
\begin{equation}
\mathcal{E}_{K}(\Omega, N) = \min_{\omega_N \subset \Omega} E_K(\omega_N).
\end{equation}
We also define the continuous energy
\begin{equation}\label{eq:Continuous Energy Definition}
I_K(\nu) = \int_{\Omega}\int_{\Omega} K(x,y) d \nu(x) d\nu(y)
\end{equation}
for finite signed Borel measures $\nu \in \mathcal{M}(\Omega)$, when well-defined. We define the Wiener constant as the minimal continuous energy over probability measures, i.e.
\begin{equation}
W_K(\Omega) = \inf_{\mu \in \mathcal{P}(\Omega)} I_K(\mu). 
\end{equation}

\begin{defin}
We say that $K$ is \textbf{conditionally  positive definite} if for all $\nu \in \mathcal{M}(\Omega)$ such that $\nu(\Omega) = 0$ and the energy \eqref{eq:Continuous Energy Definition} is well-defined, 
$$I_K(\nu) \geq 0.$$
We say $K$ is \textbf{conditionally strictly positive definite} if the inequality is strict whenever $\nu \neq 0$.
\end{defin}

\begin{thm}\label{thm:CSPD means unique minimzer}\cite{BorHS19}*{Thm. 4.2.7}
If $K$ is conditionally strictly positive definite on $\Omega$ and $W_K(\Omega) < \infty$, then $I_K$ has a unique minimizer in $\mathcal{P}(\Omega)$.
\end{thm}

Although \cite{BorHS19}*{Thm. 4.2.7} is stated for compact subsets of Euclidean spaces, existence follows from \cite{Fug60}*{Thm. 2.3}, and uniqueness from conditional strict positive definiteness as in \cite{BilMV22}*{Cor. 2.12}.

Our main result involves subsets of the Euclidean spaces, and we will use $\rho(x,y) = \|x-y\|$ to be the Euclidean distance. Generally, for $f:[0,\operatorname{diam}_{\varrho}(\Omega)^2] \rightarrow (- \infty, \infty]$ lower semi-continuous, let $K_f(x,y) := f(\varrho(x,y)^2)$, and $I_f(\mu) = I_{K_f}(\mu)$. We are interested in the energy of the Riesz kernels, denoted by
\begin{equation}
K_s(x,y) := f_s( \rho(x,y)^2 )
\end{equation}
where
\begin{equation}\label{eq:Riesz kernel functions}
f_s(t) :=  \begin{cases}
\frac{1}{s} t^{-s/2} & s \neq 0\\
- \frac{1}{2} \log( t) & s =0
\end{cases}.
\end{equation}
Note that using this kernel gives the energies
\[
\sum_{i\neq j}\frac1{ s \|x_i-x_j\|^s},\quad s\neq 0,
\]
from \eqref{eq:Esintro}. {Many works on Riesz energies do not include the factor $\frac{1}{s}$, but we include it here as makes $f_s$ a decreasing function for all $s$, allowing us to discuss energy minimization without treating the cases of positive and negative $s$ separately. It also shows that logarithmic energy is the natural candidate for $s=0$, as $\lim\limits_{s \rightarrow 0} \frac{1}{s}(t^{-s/2}-1) = - \frac{1}{2} \log(t)$ for all $t > 0$.}
In the subsequent sections, we abuse notation and denote the Riesz energies by
$$ E_s(\omega_N) = E_{K_s}(\omega_N), \qquad  I_{s}(\mu) = I_{K_s}(\mu).$$

Recall from \cite{BorHS19}*{Def. 2.2.4} that a smooth function $f:(0,\infty)\to\mathbb R$ is strictly completely monotone if for all $n\geq0$ and $x\in(0,\infty)$ we have $(-1)^nf^{(n)}(x)>0$.

\begin{thm}\label{thm:Completely monotone}\cite{BorHS19}*{Thm. 4.4.7}
Suppose $-f'$ is strictly completely monotone on  $(0, \infty)$, with $\lim_{t\to\infty}f'(t)=0$ and $f(0)$ defined by $\lim_{t\to0^+}f(t)$. Then $K_f$ is conditionally strictly positive definite on any compact set $\Omega \subset \mathbb{R}^d$, and therefore, if $W_f(\Omega) < \infty$, $I_{f}$ has a unique minimizer.
\end{thm}

\subsection{Homogeneous Manifolds}\label{sec:EHM}

\noindent
The definitions in this section can be found in any standard geometry textbook, see for example \cite{GalHL87}.
\subsubsection{$G$--Homogeneous space \cite{GalHL87}*{P.31--32}}
Let $G$ be a Lie group and let $\Omega$ be a smooth manifold. We say that $\Omega$ is a $G$--homogeneous space if $G$ acts smoothly and transitively on $\Omega$. Let $x\in\Omega$ be any point and let $H=\{g\in G:gx=x\}$ be the isotropy group of $x$, which is a closed subgroup of $G$. Then, there exists a unique smooth structure on $G/H$ such that the quotient map $G\to G/H$ is a smooth fibration and the natural action of $G$ on $G/H$ is smooth. Moreover, $G/H$ is diffeomorphic to $\Omega$. 

\subsubsection{Homogeneous Riemannian space}
\cite{GalHL87}*{P. 63}. A homogeneous Riemannian space {(also named homogeneous Riemannian manifold)} $\Omega$ is a Riemannian manifold whose isometry group acts transitively on $\Omega$. That is to say, given any two elements $x,y\in\Omega$, there exists an isometry of $\Omega$ taking $x$ to $y$. The isometry group of a Riemannian manifold is always a Lie group by the Myers-Steenrod theorem \cite{MyeS39}*{Theorem 10}, 
so a homogeneous Riemannian space $\Omega$ is a $G$--homogeneous space with $G$ the group of isometries (and if $\Omega$ is compact so is $G$). In particular, if $H$ is the isotropy group of any element of $\Omega$, we have that $\Omega$ is diffeomorphic to $G/H$. We conclude that {\it any compact homogeneous Riemannian space is a quotient manifold of a compact Lie group.} {In particular, any (compact) Lie group $G$ is a (compact) homogenoeus Riemannian manifold (the subgroup $H$ is the identity element).}

  We note that not all compact, connected Riemannian manifolds that are $G$-homogenous spaces are homogeneous Riemannian manifolds. A Klein bottle $K$ can be given a compact connected Riemannian manifold structure, and it is a $G$--homogeneous space, see \cite{Mos50}. However, $K$ is not a homogeneous Riemannian manifold, as it has constant sectional Gauss curvature zero \cite{Wol11}*{2.5.5 Theorem}, but the only compact, connected homogeneous Riemannian surface with this property is the torus \cite{Wol11}*{2.7.1 Theorem}.

\subsubsection{Quotient manifolds of compact Lie groups as compact homogeneous Riemannian spaces}
Conversely, let $G$ be a compact Lie group and $H$ a closed subgroup. 
From \cite{Lee18}*{Cor. 3.15}, $G$ can be endowed with a (not necessarily unique) $G$--invariant Riemannian metric.
Since $H$ acts smoothly, freely, properly and isometrically on $G$, from \cite{GalHL87}*{Thm. 2.28}, once an invariant Riemannian structure on $G$ has been chosen, there exists a unique smooth structure and Riemannian metric on $ G/H$ such that the natural projection $G \rightarrow G/H$ is a Riemannian submersion. This makes the action of $G$ on $ G/H$ smooth, and defines a smooth Riemannian structure on $ G/H$ with the property that $G$ acts isometrically on $ G/H$, that is to say, it realizes $G/H$ as a homogeneous Riemannian space.

\subsubsection{Compact homogeneous Riemannian spaces as extrinsically homogeneous affine submanifolds}

Due to the Nash Embedding Theorem, any compact Riemannian manifold can be isometrically embedded as a submanifold of some Euclidean space of sufficiently high dimension. A stronger result for the case of homogeneous manifolds was proved by Moore. An extrinsically homogeneous submanifold of $\mathbb R^d$ is a submanifold $M\subseteq \mathbb R^d$ such that for any $x,y\in M$ there exists some isometry of the ambient space $\mathbb R^d$ that leaves $M$ invariant and takes $x$ to $y$.

Let $G,G'$ be two Lie groups acting respectively on smooth manifolds $\Omega$ and $\Omega'$. A smooth map $f:\Omega\to\Omega'$ is equivariant w.r.t. these groups if there exists a Lie group homomorphism $\phi:G\to G'$ such that $f(gp)=\phi(g)f(p)$ for all $p\in\Omega$ and $g\in G$. Then, we have 

\begin{thm}\label{th:Moore}\cite{Moo76},\cite{BerCO16}*{Theorem 2.4.2}
    Any compact homogeneous Riemannian space $\Omega$ admits an isometric embedding into some Euclidean space that is equivariant with respect to the full isometry groups of $\Omega$ and $\mathbb R^d$.
\end{thm}
\begin{rmk}
    Since any transitive group of isometries of $\Omega$ is a subgroup of its full isometry group, Theorem \ref{th:Moore} also says that any compact homogeneous Riemannian space $\Omega$ admits an isometric embedding into some Euclidean space that is equivariant with respect to any given transitive group of isometries of $\Omega$ and $\mathbb R^d$.
\end{rmk}

As a consequence of Theorem \ref{th:Moore}, {\it any compact homogeneous Riemannian space $\Omega$ can be realized as an extrinsically homogeneous submanifold of some $\mathbb R^d$}. Moreover, since the isometry group of $\Omega$ is compact, in this realization it is a subgroup of the orthonormal group $O(d)$. Then, since $\Omega$ is the orbit of any of its points under the action of its isometry group inside $O(d)$, in particular we deduce that $\Omega$ can be realized as a subset of a sphere in $\mathbb R^d$ centered at the origin. We also see that the Euclidean metric $\rho$ restricted to  $M$ is invariant under the actions of the isometry group of $M$, since $\rho$ is $O(d)$-invariant.

Note however that this realization is not unique in general. A simple example is shown by considering the manifold $S^1\dot\cup S^1$ where $S^1$ is the unit circle, which can be realized as extrinsically homogeneous in $\mathbb R^3$ by placing each circle in a parallel $yz$ plane, or in $\mathbb R^4$ by placing one circle in $\mathbb R^2\times\{(0,0)\}$ and the other one in $\{(0,0)\}\times \mathbb R^2$, among other choices. Although both realizations are extrinsically homogeneous, their ambient symmetry groups differ. In particular, only the second realization is equivariant with respect to the full intrinsic isometry group.

\section{Uniform Measure as Minimizer for Continuous Riesz Energy for Homogeneous Manifolds} \label{sec:minimizer}

For this section, we will restrict ourselves to compact homogeneous Riemannian manifolds $M \simeq G/H$, treated as extrinsically homogeneous $D$-submanifolds of $\mathbb{R}^d$, with submanifold Riemannian structure and measure $\sigma$ (recall that from Theorem \ref{th:Moore} every abstract compact homogeneous Riemannian space can be realized this way).
{ Since $G$ acts transitively by isometries on $M$, the normalized Riemannian volume measure $\sigma$ is the unique $G$-invariant probability measure on $M$ (see \cite{Fol95}*{Theorem 2.49} and \cite{GalHL87}*{Theorem 1.129}.) }

\begin{defin}
We say that a kernel $K$ is $G$-invariant if for all $g \in G$ and $x,y \in M$, $K(x,y) = K(gx, gy)$.
\end{defin}

\begin{lemma}\label{lem:CPD sigma minimizes}
{If {the lower semi--continuous kernel} $K$ is conditionally positive definite, $G$-invariant, and $I_k(\sigma) < \infty$, then $\sigma$ minimizes $I_K$. If additionally $K$ is conditionally strictly positive definite, then $\sigma$ is the unique minimizer of $I_K$}.
\end{lemma}

\begin{proof}
For any $g \in G$, define the potential $U_K^{\sigma}(y)$ by the first of the following chain of equalities and use the Change of Variables theorem to see that
\begin{align}
U_K^{\sigma}(y) := \int_{M} K(x,y) d\sigma(x) 
    = \int_{M} K(gx,gy) d\sigma(x) 
     = \int_{M} K(x,gy) d\sigma(x) 
     = U_K^{\sigma}(gy).
\end{align}
Here, $g\in G$ is any element. Since $G$ acts transitively on $M$, this means that the potential $U_K^{\sigma} = I_K(\sigma)$ {is constant} on $M$.

{Let $\nu \in \mathcal{P}(\Omega)$ and $C = \min\{0, \inf(\{ K(x,y): x,y \in \Omega \})\}$. We see that $L(x,y) = K(x,y) - C$ is $G$-invariant and nonnegative, so by Tonelli's Theorem and the symmetry of $L$ as a kernel,
\begin{align*}
I_K(\nu) - I_K(\sigma) & = I_L(\nu) - I_{L}(\sigma)\\
& = I_L(\nu) -2 \int_{\Omega} U_L^{\sigma}(x) d\nu(x) + I_L(\sigma) \\
& = I_L(\nu) - \int_{\Omega} \int_{\Omega} L(x,y) d\nu(x) d\sigma(y) - \int_{\Omega} \int_{\Omega} L(x,y) d\sigma(x) d\nu(y) + I_L(\sigma) \\
& = I_L(\nu - \sigma)\\
& = I_K(\nu - \sigma) \\
& \geq 0.
\end{align*}
The last inequality follows from $K$ being conditionally positive definite. If $K$ is conditionally strictly positive definite, then the inequality is strict unless $\nu = \sigma$, making $\sigma$ the unique minimizer.}
\end{proof}

{This result can be viewed as an analogue of part of \cite{BilMV22}*{Theorem 3.5}. In that setting, the authors assumed continuity of the kernel and were able to minimize over signed probability measures. A related result for strictly positive definite invariant kernels on compact homogeneous manifolds was also proved in \cite{DamLRS09}*{Lemma 3.1}; see also \cite{DamG03} for the sphere. A general proof for the uniqueness of minimizers for conditionally strictly positive definite kernels can be found in \cite{BorHS19}*{Theorem 4.2.7}.}

Since the Euclidean distance $\rho$ is $G$-invariant, we have the following

\begin{crlr}\label{cor:continuous}
    Suppose $f:[0,diam_{\rho}(M)^2] \rightarrow(- \infty, \infty]$ is lower semicontinuous such that $K_f(x,y) = f( \rho(x,y)^2)$ is conditionally strictly positive definite on $M$. Then $\sigma$ is the unique minimizer of $I_{K_f}$.
\end{crlr}

In particular, it is easy enough to check that the Riesz kernels, for $-2 < s < D$, are conditionally strictly positive definite on $M$, using Theorem \ref{thm:Completely monotone} and the fact that
\[
f_s(t)=\frac1st^{-s/2}\quad\Rightarrow -f_s'(t)=\frac12t^{-1-s/2},
\]
with the last strictly completely monotone if $s>-2$ (with a similar computation for the case $s=0$). This completes the proof of the following corollary:

\begin{crlr}\label{cor:Riesz minimized by uniform measure}
    If $-2 < s <D$, then $\sigma$ is the unique minimizer of $I_{s}$ over $\mathcal{P}(M)$.
\end{crlr}

\section{Ahlfors Regularity and Upper Bounds on Energy} \label{sec:regularity}

We call a metric measure space $(\Omega, \varrho, \mu)$ \textbf{Ahlfors regular} metric measure space of dimension $D>0$ (or Ahlfors $D$-regular) if there are two positive constants $c_1, c_2$ such that for all $x \in \Omega$ and $0 < r \leq \operatorname{diam}_{\varrho}(\Omega)$,
\begin{equation}\label{eq:Ahlfors Regular def}
c_1 r^D \leq \mu \big( B_{\varrho}(x,r) \big) \leq c_2 r^D.
\end{equation}

\begin{thm}[\cite{GigL17}, Theorem 2]\label{thm:GL Equal area partition}
Let $(\Omega, \rho, \mu)$ be a compact, connected, Ahlfors regular metric measure space of dimension $D$ such that $\mu(\Omega) < \infty$. Then there exist constants $c_3, c_4 > 0$ such that for all $N \in \mathbb{N}$, there is a partition of $\Omega$ into $N$ parts, each of measure $\frac{\mu(\Omega)}{N}$ and each containing a ball of radius $c_3 N^{-1/D}$ and each contained in a ball of radius $c_4 N^{-1/D}$.
\end{thm}

\begin{rmk}
Although the main result of \cite{GigL17} is valid in greater generality, we will only apply this result to Riemannian manifolds, where the parameter $D$ is a positive integer.
\end{rmk}

\begin{rmk}
Connectedness rules out a divisibility obstruction: 
if $\Omega$ splits into two connected components $A$ and $B$ with $\operatorname{dist}(A,B)>0$, then for large $N$ any $O(N^{-1/D})$-diameter partition element must lie entirely in one component. 
So an equal-measure partition into $N$ pieces would force $N\mu(A)/\mu(\Omega)\in\mathbb{N}$, which need not hold.
\end{rmk}

\begin{rmk}\label{rmk:connected components Ahlfors reg}
Suppose $(\Omega,\varrho,\mu)$ is Ahlfors $D$-regular with constants $c_1,c_2$, and suppose $\Omega=\Omega_1\cup\cdots\cup\Omega_k$ {(disjoint union)}, where each $\Omega_j$ is nonempty and compact {in the metric topology}, with $k\geq 2$.
Fix $j$, and let $\eta_j=\frac12\min_{\ell\ne j}\operatorname{dist}_{\varrho}(\Omega_j,\Omega_\ell)>0$, which is positive by compactness and finiteness. For $x\in\Omega_j$, the upper Ahlfors bound for $(\Omega_j,\varrho,\mu|_{\Omega_j})$ follows from 
\begin{align}
\mu(B_{\varrho}(x,r)\cap\Omega_j)\leq \mu(B_{\varrho}(x,r))\leq c_2r^D.
\end{align}
For the lower bound, if $0<r\leq \eta_j$, then 
$B_{\varrho}(x,r)\subset\Omega_j$, so $\mu(B_{\varrho}(x,r)\cap\Omega_j)\ge c_1r^D$. 
If $\eta_j<r\leq \operatorname{diam}_{\varrho}(\Omega_j)$, 
monotonicity gives 
\begin{align}
\mu(B_{\varrho}(x,r)\cap\Omega_j) 
    \geq \mu(B_{\varrho}(x,\eta_j) \cap \Omega_j) 
    \geq c_1\eta_j^D
    \geq c_1(\eta_j/\operatorname{diam}_{\varrho}(\Omega_j))^D r^D .
\end{align}
Hence, each $(\Omega_j,\varrho,\mu|_{\Omega_j})$ is Ahlfors $D$-regular. 
\end{rmk}

\subsection{Upper Bounds on Energy from Jittered Sampling}

Let $(\Omega,\rho,\mu)$  be an Ahlfors regular space. The following result bounds the extremal discrete energy in a quite general context. It has the first correct order asymptotic, $W_K(\Omega)N^2$, if applied to the extremal measure $\mu$ of a given potential $K$, and in other cases it just yields an upper bound of the form $\mathrm{Constant}\cdot N^2$. Note that the extremal measure does not always define an Ahlfors regular space (think for example on the minimizing measure for the logarithmic potential in the torus $\mathbb{T}^2$ embedded in $\mathbb R^3$, {see \cite{BorHS19}*{Section 4.7} or \cite{HarSS07}*{Corollary 9}}).

\begin{thm}\label{Thm:Jittered Sampling Bound for Sets with finite connected components}
Let $\mu \in \mathcal{P}(\Omega)$, $\varrho$ be a metric on $\Omega$, and $f:[0, \operatorname{diam}_{\varrho}(\Omega)^2] \rightarrow (- \infty, \infty]$ be lower semi-continuous and decreasing such that $I_{K_f}(\mu)$ is finite, and suppose that $\Omega$ is the disjoint union of $ \Omega_1, ..., \Omega_k$, each being a nonempty, compact, connected set such that $\mu(\Omega_j) > 0$. If $(\Omega, \varrho, \mu)$ is Ahlfors $D$-regular, then  there exists a constant $p>0$, and a constant $a \geq 0$ such that for all $N \in \mathbb{N}$ sufficiently large
\begin{equation}
\mathcal{E}_{K_f}(\Omega, N) \leq I_{K_f}(\mu) N^2 - N f \Big( p^2 N^{-2/D} \Big) + a.
\end{equation}
\end{thm}

\begin{proof}
Suppose first that $f$ is nonnegative in $[0, \operatorname{diam}_{\varrho}(\Omega)^2]$. 

For each $j \in \{ 1, ..., k\}$ let $b_j = \mu(\Omega_j)$, and note that $(\Omega_j, \varrho, {\mu|_{\Omega_j}})$
is Ahlfors $D$-regular by Remark \ref{rmk:connected components Ahlfors reg}. For $i,j\in\{1,\ldots,k\}$, set
\begin{align}
U_{ij} &:= \int_{\Omega_i}\int_{\Omega_j}
    f\big(\varrho^2(x,y)\big)\;d\mu(x)\;d\mu(y),
&  \Lambda_i := \frac{1}{b_i}\sum_{j=1}^k U_{ij}.
\end{align}
Since $f\geq 0$ and $I_{K_f}(\mu)<\infty$, these quantities are finite and $\sum\limits_{i,j=1}^k U_{ij}=I_{K_f}(\mu)$. Choose $N_1,\ldots,N_k \in \mathbb{N}_0$ as follows. For $j \in \{1,..., k\}$, let $m_j=\lfloor b_jN\rfloor$, $r_j=b_jN-m_j$, and let $L=N-\sum_{j=1}^k m_j=\sum_{j=1}^k r_j$. Let $S_N\subset\{1,\ldots,k\}$ have cardinality $L$ and contain the indices corresponding to the $L$ smallest values of $\Lambda_j$. Define
\begin{align}
N_j=m_j+\one_{S_N}(j),
\qquad
\varepsilon _j=N_j-b_jN.
\end{align}
Then $\sum_{j=1}^{k} N_j=N$, $|N_j-b_jN|\leq 1$, $\sum_{j=1}^k\varepsilon _j=0$, and
\begin{align}
\sum_{j=1}^{k}\varepsilon _j\Lambda_j=
\sum_{j\in S_N}\Lambda_j-\sum_{j=1}^{k}r_j\Lambda_j
\leq 0.
\end{align}
The last inequality follows because $0\leq r_j<1$, $\sum_{j=1}^k r_j=L$, and $S_N$ selects the $L$ smallest values of $\Lambda_j$.
Assume $N$ sufficiently large so that $N_j > 0$ for all $j$. By Theorem \ref{thm:GL Equal area partition}, for each $j \in \{1, ..., k\}$, there exists a partition $\{P_{j,1},\dots, P_{j,N_j} \}$ of $\Omega_j$ such that $\mu(P_{j,i})=b_j/N_j$ and 
\begin{equation}
\operatorname{diam}_{\varrho}(P_{j,i})\leq c_j N_j^{-1/D} \leq p_j N^{-1/D}.
\end{equation}
Here $c_j$ is independent of $N_j$. Since $|N_j-b_jN|\leq 1$, for sufficiently large $N$ we have $N_j\geq b_jN/2$. Thus, the second inequality holds with $p_j=c_j(2/b_j)^{1/D}$. We then see that for all $j \in \{1, ..., k\}$ and $i \in \{1, ..., N_j\}$,
\begin{equation}
\operatorname{diam}_{\varrho}(P_{j,i})\leq p N^{-1/D},
\end{equation}
where $p = \max\{ p_1, ..., p_k\}$.

Let $\mu_{j,i}$ denote the normalized restriction of $\mu$ on $P_{j,i}$ so that $\mu_{j,i}$ is a probability measure. Choosing one point independently from each partition cell according to these probability measures, we bound the minimal energy by the expected energy of the resulting configuration:
    \begin{align*}
        \mathcal E_{K_f}(\Omega,N) 
        & \leq 2 \sum_{1\leq i <j\leq k} \sum_{n=1}^{N_i} \sum_{m=1}^{N_j} \int_{P_{i,n}} \int_{P_{j,m}} f\big(\varrho^2(x_{i,n} ,x_{j,m} )\big) \;d\mu_{i,n}(x_{i,n}) \; d\mu_{j,m}(x_{j,m})\\
        & \qquad + 2 \sum_{j=1}^k \sum_{1 \leq n< m \leq N_j}  \int_{P_{j,n}} \int_{P_{j,m}} f\big(\varrho^2(x_{j,n} ,x_{j,m} )\big) \;d\mu_{j,n}(x_{j,n}) \; d\mu_{j,m}(x_{j,m})\\
        & = \sum_{i,j=1}^{k} \sum_{n=1}^{N_i} \sum_{m=1}^{N_j} \int_{P_{i,n}} \int_{P_{j,m}} f\big(\varrho^2(x_{i,n} ,x_{j,m} )\big) \;d\mu_{i,n}(x_{i,n}) \; d\mu_{j,m}(x_{j,m})\\
            & \hspace*{2cm} - \sum_{i=1}^k \sum_{n=1}^{N_i} \int_{P_{i,n}} \int_{P_{i,n}} f\big(\varrho^2(x,y)\big) \;d\mu_{i,n}(x) \; d\mu_{i,n}(y)\\
            & = \sum_{i,j=1}^{k} \frac{N_i}{b_i} \frac{N_j}{b_j} \sum_{n=1}^{N_i} \sum_{m=1}^{N_j} \int_{P_{i,n}} \int_{P_{j,m}} f\big(\varrho^2(x_{i,n} ,x_{j,m} )\big) \;d\mu(x_{i,n}) \; d\mu(x_{j,m})\\
            & \hspace*{2cm} - \sum_{i=1}^k  \frac{N_i^2}{b_i^2} \sum_{n=1}^{N_i} \int_{P_{i,n}} \int_{P_{i,n}} f\big(\varrho^2(x,y)\big) \;d\mu(x) \; d\mu(y)
    \end{align*}
    
For the last term, notice that since $\operatorname{diam}_{\varrho}(P_{i,n})\leq p N^{-1/D}$ uniformly over choices of $i$ and $n$, and $f$ is decreasing, we have 
\begin{align*}
    -  \sum_{i=1}^k \frac{N_i^2}{b_i^2}  \sum_{n=1}^{N_i}\int_{P_{i,n}} \int_{P_{i,n}}  &  f\big(\varrho^2(x,y)\big) \;d\mu(x) \; d\mu(y)\\
    & \leq -  \sum_{i=1}^k \frac{N_i^2}{b_i^2}  \sum_{n=1}^{N_i}\int_{P_{i,n}} \int_{P_{i,n}} f\big( p^2 N^{-2/D} \big) \;d\mu(x) \; d\mu(y)\\
    & = -  \sum_{i=1}^k  \frac{N_i^2}{b_i^2} \sum_{n=1}^{N_i}  f\big( p^2 N^{-2/D} \big) \frac{b_i^2}{N_i^2}\\
    & = -N  f\big( p^2 N^{-2/D} \big).
\end{align*}    

{Define 
\begin{align}
a_f := \sum_{i,j=1}^{k}\frac{1}{b_i b_j}U_{ij} <\infty. 
\end{align}
Since $f\geq 0$, we also have $a_f\geq 0$. The sets $P_{i,n}$ partition $\Omega_i$. Using $N_i=b_iN+\varepsilon _i$, $U_{ij}=U_{ji}$, and the choice of the $\varepsilon _i$, we obtain}   
\begin{align*}
\mathcal E_{K_f}(\Omega,N)    
& \leq \sum_{i,j=1}^{k} \frac{N_i}{b_i}\frac{N_j}{b_j}U_{ij}
    -N  f\big( p^2 N^{-2/D} \big)\\
& = N^2 I_{K_f}(\mu)
    +2N\sum_{i=1}^{k}\varepsilon _i\Lambda_i
    +\sum_{i,j=1}^{k}\frac{\varepsilon _i\varepsilon _j}{b_i b_j}U_{ij}
    -N  f\big( p^2 N^{-2/D} \big)\\
& \leq N^2 I_{K_f}(\mu)
    - N  f\big( p^2 N^{-2/D} \big)  + a_f.
\end{align*}
Here the last inequality uses $\sum_{i=1}^k\varepsilon _i\Lambda_i\leq 0$, $|\varepsilon _i|\leq 1$, and $U_{ij}\geq 0$.
    
Now, for a general $f$, since it is a lower semi-continuous function defined in a compact set, it is lower bounded and can be written as $f = g - C$ with $g$ a nonnegative function and $C$ some constant.  Applying the nonnegative case to $g$, with {nonnegative} constant $a_g$, gives
\begin{align*}
\mathcal E_{K_f}(\Omega,N) &=  \mathcal E_{K_g}(\Omega,N) -   CN^2 + CN\\
& \leq N^2 I_{K_g}(\mu) -N  g\big( p^2 N^{-2/D} \big) + a_g   -   CN^2 + CN\\
& = N^2 I_{K_f}(\mu) -   N  f\big( p^2 N^{-2/D} \big)  + a_g,  
\end{align*}
which is the desired result.
\end{proof}

\begin{rmk}
 The constant term in Theorem \ref{Thm:Jittered Sampling Bound for Sets with finite connected components} is not something that can necessarily be avoided, even if one were to improve upon the upper bound. Consider in $S_1 \cup S_2 \subset \mathbb{R}^4$, where $S_1$ is the unit circle in the first two coordinates, and $S_2$ is the unit circle in the latter two. This is a {(extrinsically) homogeneous submanifold of $\mathbb R^4$.}
 Since the circles are on perpendicular hyperplanes, every point in $S_1$ will be distance $\sqrt{2}$ away from every point in $S_2$. For Riesz energy for $-2 < s < 1$, the equilibrium measure would be $ \sigma = \frac{1}{2}( \sigma_1 + \sigma_2)$ where $\sigma_i$ is the uniform measure on $S_i$, and $\sigma$ is the uniform measure on $S_1 \cup S_2$. The minimal Riesz energy is then 
 \begin{equation}
I_s(\sigma) = \frac{1}{2} I_s(\sigma_1) + \frac{1}{2 s} 2^{-s/2},\quad \text{where }I_s(\sigma_1)=\frac{2^{-s}\Gamma\left(\frac{1-s}{2}\right)}{s\sqrt\pi\Gamma\left(1-\frac{s}{2}\right)}.
 \end{equation}
 The first term comes from $S_1$ interacting with itself and $S_2$ interacting with itself, and the second term comes from the interactions between $S_1$ and $S_2$. See \cite{BraHS09} for the value of $I_s(\sigma_1)$.

If we are to distribute $M-K$ points in $S_1$ and $M-K+1$ points in $S_2$ for some $s\in(-2,-1)$, we get ({see \cite{BraHS09}*{Theorem 1.1}}):
\begin{align*}
    E_s(\omega_N^*) & = \mathcal{E}_s(\mathbb{S}^1, M-K) + \mathcal{E}_s(\mathbb{S}^1, M+1+K) + 2 (M-K) (M+1+K) \frac{1}{s} 2^{-s/2} \\
    & = I_s(\sigma_1) \Big( (M-K)^2 + (M+1+K)^2 \Big) + \frac{2\zeta(s)}{s(2\pi)^s} \Big( (M-K)^{s+1} +(M+1+K)^{s+1} \Big) \\
        & \hspace*{6cm} + 2 (M-K) (M+1+K) \frac{1}{s} 2^{-s/2} + \mathrm{O}(M^{s-1}) \\
        &=I_s(\sigma)N^2+\frac12(2K+1)^2P(s)+\frac{2\zeta(s)}{s(2\pi)^s} \Big( (M-K)^{s+1} +(M+1+K)^{s+1} \Big) +o(1),
\end{align*}
where $P(s)=I_s(\sigma_1)-\frac1s2^{-s/2}$. Since $P(-1)=\sqrt{2}-\frac4\pi\geq1/10$, we have that $P(s)>1/20$ for $s\in(-1-\epsilon,1)$, for some $\epsilon>0$. In that range, we distinguish two cases:
\begin{itemize}
\item If $K\geq M/2$, then we conclude $E_s(\omega_N^*)\geq N^2(I_s(\sigma)+P(s)/8)+O(1)\geq  I_s(\sigma)N^2+1$ for large enough $N$.
\item If $0 \leq K\leq M/2$, then $E_s(\omega_N^*)=I_s(\sigma)N^2+\frac12(2K+1)^2P(s)+o(1)\geq I_s(\sigma)N^2+1/40+o(1)\geq I_s(\sigma)N^2+1/50$ for large enough $N$.
\end{itemize}
In both cases we have $E_s(\omega_N^*)\geq I_s(\sigma)N^2+1/50$ for large enough $N$, which shows that the constant $a$ in Theorem \ref{Thm:Jittered Sampling Bound for Sets with finite connected components} cannot be removed in general.
\end{rmk}

When $\Omega$ is connected, the additive constant can be omitted.
For related jittered sampling bounds, see
\cite{BorHS19}*{Theorem 6.4.2} and
\cite{AndDGMS23}*{Section 4.1}. 
\begin{crlr}\label{Cor:Jittered Sampling Bound for Connected Sets}
Let $\mu \in \mathcal{P}(\Omega)$, $\varrho$ a metric on $\Omega$, and $f:[0, \operatorname{diam}_{\varrho}(\Omega)^2] \rightarrow (- \infty, \infty]$ be lower semi-continuous and decreasing such that $I_{K_f}(\mu)$ is finite. If $\Omega$ is compact and connected, and $(\Omega, \varrho, \mu)$ is Ahlfors $D$-regular, then  there exists a constant $p>0$ such that for all $N \in \mathbb{N}$ sufficiently large
\begin{equation}
\mathcal{E}_{K_f}(\Omega, N) \leq I_{K_f}(\mu) N^2 - N f \Big( p^2 N^{-2/D} \Big).
\end{equation}
\end{crlr}

In the connected case, $k=1$, $b_1=1$, and $N_1=N$, so $\varepsilon_1=0$. Consequently, both rounding-error terms in the proof of Theorem \ref{Thm:Jittered Sampling Bound for Sets with finite connected components} vanish, giving the stated bound without an additive constant.

\subsection{For Homogeneous Riemannian Manifolds}
We now apply Theorem \ref{Thm:Jittered Sampling Bound for Sets with finite connected components} to compact extrinsically homogeneous submanifolds of $\mathbb R^d$. In the following corollary, $\sigma$ denotes the normalized submanifold volume measure.
\begin{crlr}\label{cor:homogeneousjitteredimproved}
    Let $M=M_1\cup\cdots\cup M_k\subseteq\mathbb R^d$ be a $D-$dimensional extrinsically homogeneous and compact submanifold of $\mathbb R^d$, with $M_i$ the connected components of $M$, and $f:[0, diam_{\rho}(M)^2] \rightarrow (- \infty, \infty]$ be lower semi-continuous, decreasing, and such that $I_{K_f}(\sigma) < \infty$. Then, there exists a constant $p>0$ such that for all $N \in \mathbb{N}$ sufficiently large, we have
\begin{equation}
\mathcal{E}_{K_f}(M, N) \leq I_{K_f}(\sigma) N^2 - N f \Big( p^2 N^{-2/D} \Big)+O(1).
\end{equation}
If $k = 1$, then the the constant term may be removed.
\end{crlr}

\begin{proof}
By Theorem \ref{thm:Ahlfors Reg of Connected Submanifolds}, $(M,\rho,\sigma)$ is Ahlfors $D$-regular. Since $M$ is compact and smooth, it has finitely many connected components, each of positive $\sigma$-measure. The bound therefore follows from Theorem \ref{Thm:Jittered Sampling Bound for Sets with finite connected components}. If $k=1$, Corollary \ref{Cor:Jittered Sampling Bound for Connected Sets} gives the bound without an additive constant.
\end{proof}

\begin{thm}\label{thm:Ahlfors Reg of Connected Submanifolds}
	Let $M$ be a compact, embedded smooth $D$-submanifold of $\mathbb{R}^d$. If $\rho$ is the Euclidean distance and $\sigma$ is the submanifold volume measure, then $(M,\rho,\sigma)$ is Ahlfors regular of dimension $D$.
\end{thm}

\begin{proof}
	We denote
	\begin{align*}
		\hat B_\rho(x,r)=&\{y\in \mathbb{R}^d:\|x-y\|<r\}\\
		B_\rho(x,r)=&\{y\in M:\|x-y\|<r\}=\hat B_\rho(x,r)\cap M.
	\end{align*}
	We need to show that there exists positive constants $c_1,c_2$ such that for all $x\in M$ and $0<r\leq  \mathrm{diam}(M)$ we have
	\begin{equation}\label{eq:Ahlfors}
	c_1r^D\leq\sigma(B_\rho(x,r))\leq c_2r^D.
	\end{equation}
	First, note that we can assume that $r<\epsilon$ 
    for any fixed $\epsilon$: if the property above holds for all $r\in(0,\epsilon)$, then for any $x\in M$ and any larger $r$ we have 
	\[
	\frac{c_1\epsilon^Dr^D}{\mathrm{diam}(M)^D}\leq c_1\epsilon^D\leq \sigma(B_\rho(x,\epsilon))\leq\sigma(B_\rho(x,r))\leq \operatorname{Vol}(M)\leq \frac{\operatorname{Vol}(M)}{\epsilon^D}r^D,
	\]
	and hence \eqref{eq:Ahlfors} holds redefining
	\[
	c_1'=\frac{c_1\epsilon^D}{\mathrm{diam}(M)^D},\quad c_2'=\frac{\operatorname{Vol}(M)}{\epsilon^D}.
	\]
	Now, since $M$ is an embedded submanifold of $\mathbb{R}^d$, for any point $x\in M$ there exists a neighborhood $U_x$ of $x$ in $\mathbb{R}^d$ and a diffeomorphism
	\[
	\begin{matrix}
		\varphi_x:&U_x&\to&\mathbb{R}^d=\mathbb{R}^{D}\times\mathbb{R}^{d-D}
	\end{matrix}
	\]
	such that $\varphi_x(x)=0$ and $\varphi_x(U_x\cap M)=\mathbb{R}^D\times\{0\}$ defines a smooth chart of $M$ close to $x$. 
    Since $\varphi_x$ is a diffeomorphism, its derivative $D\varphi_x(y)$ is invertible everywhere. Restricting $\varphi_x$ to $V_x=\varphi_x^{-1}(\hat B_\rho(0,1))$ we can assume that both $D\varphi_x(y)$ and $D\varphi_x(y)^{-1}$ have operator norm bounded above by a constant $C_x$. Let $\epsilon_x>0$ be such that $\hat B_\rho(x,2\epsilon_x)\subseteq V_x$, and consider the ball $\hat B_x=\hat B_\rho(x,\epsilon_x)$. Since all such balls are open and $M$ is compact, there exists a finite subcover
	\[
	\hat B_{x_1},\ldots,\hat B_{x_k}
	\]
	of $M$. Taking $C=\max(C_{x_1},\ldots,C_{x_k})$ we thus have a collection of diffeomorphisms $\phi_{i}=\varphi_{x_i}\mid_{\hat B_\rho(x_i,2\epsilon)}$ with the following properties:
	\begin{itemize}
		\item Each $x\in M$ belongs to at least one $\hat B_{x_i}=\hat B_\rho(x_i,\epsilon_{x_i})$.
		\item Each $\phi_i$ is a diffeomorphism from $\hat B_\rho(x_i,2\epsilon_{x_i})$ to an open subset of the unit ball in $\mathbb{R}^d$.
		\item The image $\phi_i(\hat B_\rho(x_i,2\epsilon_{x_i})\cap M)$ is contained in $\mathbb{R}^{D}\times\{0\}$.
		\item The derivatives $D\phi_i(x)$ and their inverses $D\phi_i(x)^{-1}$ have operator norm bounded above by $C>0$ (a constant independent of $x\in M$). In particular, the Jacobian restricted to the tangent space to $M$ satisfies
		\begin{equation}\label{eq:jac}
		\frac{1}{C^D}\leq Jac(\phi_i^{-1}\mid_{\mathbb{R}^D\times\{0\}}(z))\leq C^D,\quad {z\in \phi_i (M\cap \hat B_\rho(x_i,2\epsilon_{x_i}))}
		\end{equation}
        and the distance between two points, $x, y$, in the domain of $\phi_i$ satisfies
		\begin{equation}\label{eq:distances}
		\frac1C \|\phi_i(x)-\phi_i(y)\|\leq \|x-y\|\leq C\|\phi_i(x)-\phi_i(y)\|
		\end{equation}
	\end{itemize}
	Now we prove our result.
    Let $r<\epsilon=\min(\epsilon_{x_1},\ldots,\epsilon_{x_k})$, and let $x\in M$. Let $x_i$ be such that $x\in \hat B_{x_i}$. Then, $\hat B_\rho(x,r)\subseteq \hat B_\rho(x,\epsilon)\subseteq \hat B_\rho(x_i,2\epsilon)\subseteq \hat B_\rho(x_i,2\epsilon_{x_i})$. In particular, $\hat B_\rho(x,r)$ is in the domain of $\phi_i$ and we can apply the Change of Variables Theorem to compute the volume of $B_\rho(x,r)=\hat B_\rho(x,r)\cap M$:
	\begin{align*}
	\sigma(B_\rho(x,r))& =\int_{z\in \phi_i(B_\rho(x,r))}
    \operatorname{Jac}(\phi_i^{-1}\mid_{\mathbb{R}^D\times\{0\}}(z))\,dz\\
	& \overset{\eqref{eq:jac}}{\leq} C^D \operatorname{Vol}_{\mathbb{R}^D}(\phi_i(B_\rho(x,r)))\\
	& \overset{\eqref{eq:distances}}{\leq} C^D \operatorname{Vol}_{\mathbb{R}^D}(B_{\mathbb{R}^D}(\phi_i(x),Cr))\\
	 & \leq c_2r^D,
	\end{align*}
	for some $c_2\geq0$. Similarly,
		\begin{align*}
		\sigma(B_\rho(x,r))=&\int_{z\in \phi_i(B_\rho(x,r))}Jac(\phi_i^{-1}\mid_{\mathbb{R}^D\times\{0\}}(z))\,dz\\\overset{\eqref{eq:jac}}{\geq}& \frac{1}{C^D} \operatorname{Vol}_{\mathbb{R}^D}(\phi_i(B_\rho(x,r)))\\
		\overset{\eqref{eq:distances}}{\geq}& \frac{1}{C^D} \operatorname{Vol}_{\mathbb{R}^D}(B_{\mathbb{R}^D}(\phi_i(x),r/C))\\
		\geq &c_1r^D,
	\end{align*}
	for some other constant $c_1$. The proof is finished.
	\end{proof}

\section{Lower Bound} \label{sec:lowerbd}

For this section, we will restrict ourselves to compact homogeneous Riemannian manifolds $M \simeq G/H$, treated as extrinsically homogeneous $D$-submanifolds of $\mathbb{R}^d$, with submanifold Riemannian structure and measure $\sigma$ (recall that from Theorem \ref{th:Moore} every abstract homogeneous Riemannian space can be realized this way).

\begin{thm}\label{thm:Simple linear programming lower bound}
Suppose $K$ and $h$ are $G$-invariant kernels, with $h$ being continuous and conditionally positive definite and $K(x,y) \geq h(x,y)$ for all $x,y \in M$. Then for any point set $\omega_N \subset M$,
\begin{equation}\label{eq:Simple linear programming lower bound}
E_{K}(\omega_N) \geq E_h(\omega_N) \geq 
I_h(\sigma)N^2 - N h(x,x).
\end{equation}
\end{thm}
Note that due to $G$ being transitive on $M$, and $h$ being $G$-invariant, $h(x,x)$ is constant on $M$.

\begin{proof}
Defining $\nu_{\omega_N} = \frac{1}{N} \sum_{j=1}^{N} \delta_{z_j}$, we have
\begin{align*}
 \sum_{i \neq j} K( z_i, z_j) & \geq \sum_{i \neq j} h( z_i, z_j)\\
& = \sum_{i,j=1}^{N} h( z_i, z_j) - \sum_{i=1}^{N} h(z_i, z_i)\\
& = N^2 I_h (\nu_{\omega_N}) - N h(x,x) \\
& \geq N^2 I_h (\sigma) - N h(x,x).
\end{align*}
The last inequality follows from Lemma \ref{lem:CPD sigma minimizes}.
\end{proof}

For $k \in \mathbb{N}_0$, $f:[0,\infty) \rightarrow (- \infty, \infty]$ lower semicontinuous, infinitely differentiable on $(0, \infty)$ such that $- f'$ is completely monotone on that interval, and $\delta\geq 0$, let
\begin{equation}\label{eq:Energy of derivative of modified kernel}
I_{f,k, \delta}:= (-1)^k \int_{M} \int_{M} f^{(k)}( \delta + \rho(x,y)^2) d\sigma(x) d \sigma(y).
\end{equation}

\begin{thm}\label{thm:BHS 6.4.4}
Let $f:[0,\infty) \rightarrow (- \infty, \infty]$ lower semicontinuous, infinitely differentiable on $(0, \infty)$ such that $- f'$ is completely monotone on that interval. Let $n \in \mathbb{N}_0$ such that $I_{f,k,0} < \infty$ for $k \in\{ 0, ..., n\}$. Then for $\delta > 0$,
\begin{align*}
\mathcal{E}_{K_f}(M, N) & \geq I_{K_f}(\sigma) N^2 - N \sum_{k=0}^{n+1} \frac{\delta^k}{k!}(-1)^k f^{(k)}(\delta) \\
& \qquad + N^2 \frac{\delta^{n+1}}{n!} \int_{0}^{1} v^n \Big( I_{f, n+1, \delta} -  I_{f, n+1, v \delta} \Big) dv.
\end{align*}
\end{thm}
This is an analogue of \cite{BorHS19}*{Theorem 6.4.4}, and for its proof, we need to determine simpler lower bounds.

For an infinitely differentiable function $f$ so that $-f'$ is {strictly} completely monotone, let 
\begin{align}
    F^\delta_k(u) := (-1)^k f^{(k)} (u+\delta),
\end{align}
which is nonnegative for $k\geq1$ and yields
\[
I_{f,k,\delta}= \int_{M} \int_{M} F_k^{\delta}( \rho(x,y)^2) d\sigma(x) d \sigma(y).
\]
By strict complete monotonicity of this function, we know that, as a kernel $F_k^{\delta}( \rho(x,y)^2)$ {is conditionally strictly positive definite for $k\geq 0$ (and in fact is strictly positive definite for $k \geq 1$).}

\begin{lemma}\label{lm:BHS 6.4.3}
Let $f:[0, \infty) \rightarrow \mathbb{R}$ be lower semi-continuous, and infinitely differentiable on $(0, \infty)$ such that $-f'$ is {strictly} completely monotone {on $(0, \infty)$}. Then, for any integer $n\geq0$ and any $\delta>0$.
\begin{align*}
    \mathcal{E}_{K_f}(M, N) & \geq 
    \sum_{k=0}^{n+1} \frac{\delta^k}{k!} \, 
    \big[ I_{f,k,\delta}N^2- F_k^{\delta}(0)N\big].
\end{align*}
\end{lemma}
\begin{proof}
Using the Taylor expansion for $f$, for $u \in (0,\infty)$
    \begin{align}
        f(u) & = \sum_{k=0}^n \frac{(-1)^k\, \delta ^k}{k!} \, f^{(k)}(u+\delta) + \frac{(-1)^{n+1}}{n!} \int_0^\delta v^n f^{(n+1)}(u+v)\, dv \\
        & = \sum_{k=0}^n \frac{\delta ^k}{k!} \, F^\delta_k (u) + \frac{1}{n!} \int_0^\delta v^n F^v_{n+1}(u)\, dv, 
    \end{align}
whereas for $u =0$, the right hand side is a lower bound.

We bound the energy for an $N$ point configuration $\omega_N = \{z_1,\dots,z_N\}$, using Theorem \ref{thm:Simple linear programming lower bound} and the fact that $F_k^{\delta}$ is continuous and conditionally positive definite for $\delta > 0$ and $k \in \mathbb{N}_0$.
\begin{align*}
    E_{K_f}(\omega_N) 
    &= \sum _{1\leq i \neq j \leq N }f(\rho^2 (z_i,z_j))\\
    &\geq \sum _{k=0}^n \frac{\delta^k}{k!} \sum _{1\leq i \neq j \leq N } F^\delta_k \big(\rho^2 (z_i,z_j)\big) + \frac{1}{n!} \int_0^\delta v^n \, \sum_{1\leq i \neq j \leq N } F^{v}_{n+1} \big(\rho^2(z_i,z_j)\big) \, dv\\
    &\geq \sum _{k=0}^n \frac{\delta^k}{k!} \sum _{1\leq i \neq j \leq N } F^\delta_k \big(\rho^2 (z_i,z_j)\big) + \frac{1}{n!} \int_0^\delta v^n \, \sum_{1\leq i \neq j \leq N } F^{\delta}_{n+1} \big(\rho^2(z_i,z_j)\big) \, dv\\
    & \geq \sum _{k=0}^n \frac{\delta^k}{k!} \big( I_{f,k,\delta}N^2-F_k^{\delta}(0) N \big) + \frac{1}{n!}  \big( I_{f,n+1,\delta}N^2-F_{n+1}^{\delta}(0) N \big) \,\int_0^\delta v^n \, dv 
     \\
     & = \sum _{k=0}^{n+1} \frac{\delta^k}{k!} \big( I_{f,k,\delta}N^2-F_k^\delta(0)N\big).
\end{align*}
where we have also used that $F_{n+1}^v(u)\geq F_{n+1}^\delta(u)$ for $0<v<\delta$.
\end{proof}

\begin{proof}[Proof of Theorem \ref{thm:BHS 6.4.4}]
Taking advantage of the Taylor expansion (and for an appropriate change of variables), we have for  $n \in \mathbb N_0$:
\begin{align*}
    f^{(k)} (\delta+u)
    & = \sum _{j=0}^{n-k} \frac{\delta^j}{j!} f^{(k+j)} (u) + \frac{\delta^{n+1-k}}{(n-k)!}\int_0^1 (1-v)^{n-k} f^{(n+1)}(u+\delta v) \, dv
\end{align*}

We also calculate
\begin{align*}
    I_{f,k,\delta}
    & = (-1)^k \sum _{j=0}^{n-k} \frac{\delta^j}{j!} 
    \int_M \int_M f^{(k+j)} \big( \rho^2(x,y)\big) \, d \sigma (x) \, d\sigma(y) \\
    & \qquad + (-1)^k \frac{\delta^{n+1-k}}{(n-k)!}\int_0^1 (1-v)^{n-k} \int_M \int_M
    f^{(n+1)}\big(\rho^2(x,y)+\delta v\big) \, d \sigma(x) \, d \sigma(y)  \, dv\\
    & =\sum _{j=0}^{n-k} \frac{(-\delta)^j}{j!} 
    \, I_{f,k+j,0} +\frac{(-\delta)^{n+1-k}}{(n-k)!}\int_0^1 (1-v)^{n-k} \, I_{f,n+1,\delta v} \, dv
\end{align*}
and using Lemma \ref{lm:BHS 6.4.3} and separately treating the term $k=n+1$ we find
\begin{align*}
\mathcal{E}_{K_f}(M, N) 
& \geq 
    \sum_{k=0}^{n+1} \frac{\delta^k}{k!} \, 
    \big[ I_{f,k,\delta}N^2 - F_k^{\delta}(0)N\big] \\
& \geq N^2 \sum_{k=0}^{n} 
    \sum _{j=0}^{n-k} \frac{(-1)^j\delta^{k+j}}{k!\,j!} 
    \, I_{f,k+j,0} 
    + \frac{\delta^{n+1}}{(n+1)!}I_{f,n+1,\delta}N^2
    - 
    N \sum_{k=0}^{n+1} \frac{\delta^k}{k!} \, 
    F_k^\delta(0)\\
    & \hspace*{2cm} +
    N^2 (-\delta) ^{n+1} \int_0^1 I_{f,n+1,\delta v} \,   \sum_{k=0}^{n}
    \frac{(-1)^k(1-v)^{n-k}}{k!(n-k)!} \, dv
    \end{align*}
Now let $m=k+j$ in the double sum, and we have
\begin{align*}
\mathcal{E}_{K_f}(M, N) 
 & \geq N^2 
    \sum _{m=0}^{n} I_{f,m,0} \, \delta^{m}\,  \sum_{u=0}^{m} \frac{(-1)^u}{u!\,(m-u)!} 
    + \frac{\delta^{n+1}}{(n+1)!}I_{f,n+1,\delta}N^2
    - 
    N \sum_{k=0}^{n+1} \frac{\delta^k}{k!} \, 
    F_k^\delta(0)\\
    & \hspace*{2cm} + 
    N^2 \frac{(-\delta) ^{n+1}}{n!} \int_0^1 I_{f,n+1,\delta v} \,   \sum_{k=0}^{n}
    \frac{n!}{k!(n-k)!}(-1)^k(1-v)^{n-k} \, dv\\
& = N^2 I_{f,0,0} 
    - 
    N \sum_{k=0}^{n+1} \frac{\delta^k}{k!} \, 
    F_k^\delta(0) 
    - 
    N^2 \frac{\delta ^{n+1}}{n!} \left( \int_0^1 v^n \, I_{f,n+1,\delta v} \,  dv \; - \frac{I_{f,n+1,\delta}}{n+1}\right) \\
& = N^2 I_{f,0,0} 
    - 
    N \sum_{k=0}^{n+1} \frac{\delta^k}{k!} \, 
    F_k^\delta(0) 
    - 
    N^2 \frac{\delta ^{n+1}}{n!} \left( \int_0^1 v^n \, I_{f,n+1,\delta v} \,  dv \; - I_{f,n+1,\delta} \int_0^1 v^n\, dv \right) \\
& = I_{K_f}(\sigma) N^2 - N \sum_{k=0}^{n+1} \frac{\delta^k}{k!}(-1)^k f^{(k)}(\delta) 
+ N^2 \frac{\delta^{n+1}}{n!} \int_{0}^{1} v^n \Big( I_{f, n+1, \delta} -  I_{f, n+1, v \delta} \Big) dv.
\end{align*}
\end{proof}

\section{Proof of the Main Result} \label{sec:mainproof}

{We are now ready to prove our main result.}

\begin{proof}[Proof of Theorem \ref{thm:Riesz second order asymptotics}]
Due to Theorem \ref{thm:Ahlfors Reg of Connected Submanifolds}, we know that $(M, \rho, \sigma)$ is Ahlfors $D$-regular.  Theorem \ref{Thm:Jittered Sampling Bound for Sets with finite connected components}
then applies, since $M$ has finitely many connected components,
each of positive $\sigma$-measure. Thus, for some constant $p>0$,
$$ \mathcal{E}_s(M,N) \leq \begin{cases} N^2 I_s(\sigma)-  N \frac{1}{s} \Big( p^2 N^{-2/D} \Big)^{-s/2}+O(1) & -2 < s <D, s \neq 0 \\
N^2 I_0(\sigma)+  N \frac{1}{2}\log \Big( p^2 N^{-2/D} \Big)+O(1) & s = 0
\end{cases}.$$
{If $M$ is connected, we can remove the constant term, by Corollary \ref{Cor:Jittered Sampling Bound for Connected Sets}.}

We now prove the lower bound for the case $n\neq0$. Let $n \in \mathbb{N}_0$ such that $s+2n < D \leq s + 2n + 2$. Then $I_{s+2k}(\sigma) < \infty$ for $k = 0, ..., n$ and $n$ is the largest number with that property. Thus, the assumptions of Theorem \ref{thm:BHS 6.4.4} are satisfied for $f_s$ from \eqref{eq:Riesz kernel functions}, i.e. for $\delta > 0$
\begin{align*}
\mathcal{E}_{s}(M, N) & \geq I_{s}(\sigma) N^2 - N \sum_{k=0}^{n+1} \frac{\delta^k}{k!}(-1)^k f_s^{(k)}(\delta) \\
& \qquad + N^2 \frac{\delta^{n+1}}{n!} \int_{0}^{1} v^n \Big( I_{f_s, n+1, \delta} -  I_{f_s, n+1, v \delta} \Big) dv.
\end{align*}
{For $k \in \mathbb{N}$, let $c_{s,k} := (-1)^k f_s^{(k)}(1){=\frac12\left((1+s/2)(2+s/2)\cdots(k-1+s/2)\right)}$, and note that these are positive constants depending only on $s$ and $k$.}

We have that
\begin{equation}
\sum_{k=0}^{n+1} \frac{\delta^k}{k!} (-1)^k f_s^{(k)}(\delta) = f_s(\delta) + \delta^{-\frac{s}{2}} C_0,
\end{equation}
where $C_0 := \sum_{k=1}^{n+1} \frac{c_{s,k}}{k!}$. {We will use the following fact for the case $s<0$:
\begin{equation}\label{eq:C0sm0}   C_0(s<0)< \sum_{k=1}^{\infty} \frac{(-1)^k f_s^{(k)}(1)}{k!}=-\frac1s,
\end{equation}}
the last equality using Taylor expansion around $t=1$.

Due to the $G$-invariance of $\rho$ {and $\sigma$}, note that for any $g:[0, \infty) \rightarrow (-\infty, \infty)$ lower semicontinuous and for which $I_g(\sigma) < \infty$,
$$\int_{M} \int_{M} g(\rho(x,y)^2) d \sigma (x) d \sigma(y) =  \int_{M} g(\rho(x,a)^2) d \sigma (x)$$
for any $a \in M$. Using this property, the Fubini-Tonelli Theorem, and the facts that $v \leq 1$ and $(M, \rho, \sigma)$ is Ahlfors $D$-regular, we have
\begin{align*}
\tilde{J}_s(\delta) &:=  \int_{0}^{1} v^n \Big( I_{f_s, n+1, v \delta} -  I_{f_s, n+1, \delta} \Big) dv\\
& = c_{s, n+1} \int_{0}^{1} v^n \int_{M} \Bigg( \bigg( v \delta + \rho(x,a)^2 \bigg)^{- \frac{s}{2}-n-1} - \bigg( \delta + \rho(x,a)^2 \bigg)^{- \frac{s}{2}-n-1} \Bigg) d \sigma(x) dv \\
& = \frac{c_{s, n+1}(s+2n+2)}{2} \delta\int_{0}^{1} v^n \int_{M} \int_{v}^{1} \bigg( w \delta + \rho(x,a)^2 \bigg)^{- \frac{s}{2}-n-2} dw d \sigma(x) dv \\
& = \frac{c_{s, n+1}(s+2n+2)}{2} \delta\int_{0}^{1} v^n  \int_{v}^{1} \int_{0}^{\infty} \sigma \left( \left\{ x \in M : \Big( \rho(x,a)^2 + w\delta \Big)^{- \frac{s}{2}-n-2} > t \right\} \right) dt dw  dv \\
& = \frac{c_{s, n+1}(s+2n+2)}{2} \delta \int_{0}^{1} v^n  \int_{v}^{1} \int_{0}^{\infty} \sigma \left( \left\{ x \in M : \rho(x,a) < \sqrt{t^{\frac{-2}{s+2n+4}} - w \delta} \right\} \right) dt dw  dv \\
& = \frac{c_{s, n+1}(s+2n+2)}{2} \delta \int_{0}^{1} v^n  \int_{v}^{1} \int_{0}^{(w \delta)^{- \frac{s}{2}-n-2}} \sigma \left( B \Big( a,\sqrt{t^{\frac{-2}{s+2n+4}} - w \delta} \Big) \right) dt dw  dv \\
& \leq \frac{c_2 c_{s, n+1}(s+2n+2)}{2} \delta \int_{0}^{1} v^n  \int_{v}^{1} \int_{0}^{(w \delta)^{- \frac{s}{2}-n-2}} \Big(t^{\frac{-2}{s+2n+4}} - w \delta \Big)^{\frac{D}{2}} dt dw  dv
\end{align*}
where $c_2$ is as in \eqref{eq:Ahlfors Regular def}.

Making the substitutions $\delta u = t^{\frac{-2}{s+2n+4}}$, $q = u - w$, and  using Fubini-Tonelli and the fact that and $\frac{q}{w+q } \leq 1$, we have
\begin{align*}
\tilde{J}_s(\delta) & \leq \frac{c_2 c_{s, n+1}(s+2n+2)(s+2n+4)}{4} \delta^2 \int_{0}^{1} v^n  \int_{v}^{1} \int_{w}^{\infty} \Big(u \delta  - w \delta \Big)^{\frac{D}{2}} (u \delta)^{- \frac{s}{2} - n - 3} du dw  dv\\
& =  \frac{c_2 c_{s, n+1}(s+2n+2)(s+2n+4)}{4} \delta^{- \frac{s}{2}-n-1 +\frac{D}{2}} \int_{0}^{1} v^n  \int_{v}^{1} \int_{w}^{\infty} \Big(u  - w \Big)^{\frac{D}{2}} (u)^{- \frac{s}{2} - n - 3} du dw  dv\\
& =  \frac{c_2 c_{s, n+1}(s+2n+2)(s+2n+4)}{4} \delta^{- \frac{s}{2}-n-1 +\frac{D}{2}} \int_{0}^{1} v^n  \int_{v}^{1} \int_{0}^{\infty} q^{\frac{D}{2}} (q+w)^{- \frac{s}{2} - n - 3} dq dw  dv\\
& \leq   \frac{c_2 c_{s, n+1}(s+2n+2)(s+2n+4)}{4} \delta^{- \frac{s}{2}-n-1 +\frac{D}{2}} \int_{0}^{1} v^n  \int_{v}^{1} \int_{0}^{\infty} (q+w)^{\frac{D}{2}- \frac{s}{2} - n - 3} dq dw  dv\\
& =  \frac{c_2 c_{s, n+1}(s+2n+2)(s+2n+4)}{4} \delta^{- \frac{s}{2}-n-1 +\frac{D}{2}} \int_{0}^{1} v^n \int_{0}^{\infty}  \int_{v}^{1}  (q+w)^{\frac{D}{2}- \frac{s}{2} - n - 3} dw dq   dv\\
& = C' \delta^{- \frac{s}{2}-n-1 +\frac{D}{2}} < \infty,
\end{align*}
where
$$ C' = \frac{c_2 c_{s, n+1}(s+2n+2)(s+2n+4)}{4} \frac{1}{(\frac{D-s}{2})( n+2-\frac{D-s}{2})(n+1) }.$$

Thus
\begin{align*}
\mathcal{E}_s(M, N) & \geq I_s(\sigma) N^2 - f_s(\delta) N - \frac{C_0}{\delta^{s/2}}N - \tilde{J}_s(\delta) \frac{\delta^{n+1}}{n!}N^2 \\
& \geq I_s(\sigma) N^2 - f_s(\delta) N - \frac{C_0}{\delta^{s/2}}N - \frac{C'}{n!}\delta^{\frac{D-s}{2}}N^2.
\end{align*}
Setting $\delta = {\alpha}N^{-\frac{2}{D}}$ {for a fixed but arbitrary $\alpha>0$}, we obtain
{
\[
\mathcal{E}_s(M, N)\geq I_s(\sigma) N^2+\frac{N^{1+s/D}}{\alpha^{s/2}}\left(-\frac1s-C_0-\frac{C'}{n!}\alpha^{D/2}\right),
\]
proving our lower bound for $s>0$ since the constant multiplying $N^{1+s/D}$ is negative in that case. It also proves the $s<0$ case since a small enough choice of $\alpha$ gives a positive value for the term inside the parenthesis, since $-1/s-C_0>0$ from \eqref{eq:C0sm0}}. The case $s=0$ is proved similarly, using
\[
(-1)^k f_0^{(k)}(t)=\frac{(k-1)!}{2}\,t^{-k},
\qquad k\geq 1,
\]
and
\[
-Nf_0\bigl(N^{-2/D}\bigr)
=-\frac{1}{D}N\log N.
\]

\end{proof}

\section*{Acknowledgements}

The authors would like to thank Dmitriy Bilyk, Peter Grabner, Liudmyla Kryvonos, Edward Saff, David Singer, and Robert Womersley for the helpful conversations. Ryan W. Matzke was funding in part by the NSF Postdoctoral Research Fellowship Grant 2202877. Use of AI in this paper was restricted to bibliography completion.

\appendix
\section{Examples}\label{appendix:list}
\addtocontents{toc}{\protect\setcounter{tocdepth}{1}}

Here we provide some examples of compact homogeneous Riemannian spaces, together with their quotient descriptions and embeddings into Euclidean spaces. We consider the positive-dimensional members of the families below. Each embedded manifold is equipped with its induced Riemannian structure, and matrix spaces are equipped with the Frobenius norm. The ambient Euclidean spaces need not have the lowest possible dimension for these embeddings.

{The dimension of a Lie group $G$ is the same as the dimension  of the Lie algebra (as a real vector space) of $G$. The dimension of other compact homogeneous Riemannian manifolds can be determined in the following way: Suppose $\Omega$ is a compact homogeneous Riemannian manifold, $G$ is a Lie group of isometries acting transitively on $\Omega$, and $H$ is a closed subgroup of $G$ such that $G/H \simeq \Omega$. $H$ is itself a Lie group by the Closed Subgroup Theorem/Cartan's Theorem (see, e.g. \cite{Lee13}*{Theorem 20.12}, and acts smoothly, freely, and properly on $G$. Then the Quotient Manifold Theorem (see, e.g. \cite{Lee13}*{Theorem 21.10}) tells us that the orbit space $Orb(G,H)$ (i.e. the space of equivalence classes, where $x,y \in G$ are in the same equivalence class if $hx =y$ for some $h \in H$) has dimension $\dim(G) - \dim(H)$. Since $H$ is a subgroup of $G$, we see $Orb(G,H) \simeq G/H \simeq \Omega$, so $\dim(\Omega) = \dim(G) - \dim(H)$.}

\subsection{Products}

If $M_1$ and $M_2$ are compact homogeneous Riemannian manifolds, with corresponding Lie groups $G_1$ and $G_2$ and subgroups $H_1$ and $H_2$, then
\begin{align}
M_1\times M_2 \simeq (G_1\times G_2)/(H_1\times H_2).
\end{align}
Suppose that $A_1:M_1\rightarrow\mathbb{R}^{d_1}$ and $A_2:M_2\rightarrow\mathbb{R}^{d_2}$ are isometric equivariant embeddings. Then $M_1\times M_2$, with the product Riemannian structure {(see \cite{Lee18}*{Chapter 2})} has an isometric equivariant embedding
\begin{align}
A:M_1\times M_2&\rightarrow\mathbb{R}^{d_1}\times\mathbb{R}^{d_2}\simeq\mathbb{R}^{d_1+d_2},\\
A(x_1,x_2)&=\big(A_1(x_1),A_2(x_2)\big).
\end{align}
Indeed, the product group acts separately on the two factors, and the squared Euclidean distance between two images is the sum of the squared distances in the two ambient spaces. In particular, this construction applies to products of the compact Lie groups described below.

\subsection{Tori}

The tori $\mathbb{T}^D=(\mathbb{S}^1)^D$ {equipped with the product metric} are compact Lie groups and hence homogeneous spaces with quotient description $\mathbb{T}^D/\{e\}$. Writing $x\in\mathbb{T}^D$ in coordinates $x_1,\ldots,x_D\in\mathbb{R}/\mathbb{Z}$, we have the embedding $A:\mathbb{T}^D\rightarrow\mathbb{R}^{2D}$ given by
\begin{align}
A(x)=\big(\cos(2\pi x_1),\sin(2\pi x_1),\ldots,\cos(2\pi x_D),\sin(2\pi x_D)\big).
\end{align}
{ The image is a generalized Clifford torus of dimension $D$, lying on the sphere of radius $\sqrt{D}$. Translations act as rotations in the corresponding coordinate planes, so the image is extrinsically homogeneous. }

{For the standard embedding of flat tori and their induced product metric, see \cite{Lee18}*{Example 2.21}. For the higher-dimensional Clifford torus, see \cite{Gro18}*{Section 1}.}

\subsection{Orthogonal and special orthogonal groups}
The orthogonal groups $\mathrm{O}(n)$, $n\geq2$, are compact extrinsically homogeneous submanifolds of $\mathbb R^{n\times n}$.
These spaces have dimension $n(n-1)/2$. The Euclidean distance between two matrices is exactly their Frobenius distance. Left multiplication by an orthogonal matrix acts orthogonally on the ambient matrix space and transitively on $\mathrm{O}(n)$.

The special orthogonal groups $\mathrm{SO}(n)$ also have dimension $n(n-1)/2$, and left multiplication by $\mathrm{SO}(n)$ shows that their images are extrinsically homogeneous. Note that $\mathrm{SO}(2)$ is isomorphic to $\mathbb{S}^1$.

{For details on these groups see \cite{Mec19}*{Section 1.1}. Their dimensions follow from the Lie algebra descriptions in \cite{Mec19}*{Lemma 1.9}.}

\subsection{Unitary and special unitary groups}

The unitary groups $\mathrm{U}(n)$, $n\geq1$, are compact extrinsically homogeneous submanifolds of $\mathbb C^{n\times n}\equiv \mathbb R^{2n^2}$. These spaces have dimension $n^2$. Once again, the Frobenius norm gives the  Euclidean distance between two matrices, and left multiplication by a unitary matrix acts transitively on $\mathrm{U}(n)$. Note that $\mathrm{U}(1)$ is isomorphic to $\mathbb{S}^1$.

The special unitary groups $\mathrm{SU}(n)$, $n\geq2$, have dimension $n^2-1$, and left multiplication by $\mathrm{SU}(n)$ again gives extrinsic homogeneity.

{For details on these groups see \cite{Mec19}*{Section 1.1}. Their dimensions follow from the Lie algebra descriptions in \cite{Mec19}*{Lemma 1.9}.}

\subsection{Spheres}
The usual action of $\mathrm{SO}(D+1)$ shows that the sphere $\mathbb{S}^D$ is extrinsically homogeneous in $\mathbb R^{D+1}$. One can write it down as a quotient as follows:
\begin{align}
\mathbb{S}^D\simeq\mathrm{SO}(D+1)/\mathrm{SO}(D).
\end{align}

{For the standard embedding of spheres and their induced Riemannian metric, see \cite{Lee18}*{Example 2.13}. For the transitive orthogonal action, which also gives the stated quotient description and extrinsic homogeneity, see \cite{Lee18}*{Proposition 3.2}.}

\subsection{Grassmannians}\label{appendix:grassmannians}

The real Grassmannian $\mathbb{G}(k,n)$ of $k$-dimensional vector subspaces of $\mathbb{R}^n$ can be seen as the quotient manifold
\begin{align}
\mathbb{G}(k,n)\simeq\mathrm{O}(n)/\big(\mathrm{O}(k)\times\mathrm{O}(n-k)\big),
\end{align}
for $1\leq k<n$, and hence is a homogeneous manifold. It can be embedded in $\mathbb{R}^{n\times n}$ by identifying a subspace with its orthogonal projection matrix $AA^T$, where $A$ is any $n\times k$ matrix whose orthonormal columns span the subspace. The image is the set of rank $k$ orthogonal projection matrices in $\mathbb{R}^{n\times n}$, which is contained in the sphere of radius $\sqrt{k}$. The orthogonal group acts on these matrices by $P\mapsto QPQ^T$, preserving the Frobenius norm and acting transitively on the image. This realizes $\mathbb{G}(k,n)$ as an extrinsically homogeneous submanifold of $\mathbb{R}^{n^2}$ of dimension $k(n-k)$. Note that one could further reduce the dimension of the affine space to $n(n+1)/2$ using that the matrices are symmetric.
A similar construction realizes the complex Grassmannian
\begin{align}
\mathbb{G}_{\mathbb{C}}(k,n)\simeq\mathrm{U}(n)/\big(\mathrm{U}(k)\times\mathrm{U}(n-k)\big)
\end{align}
as a submanifold of $\mathbb{C}^{n\times n}\simeq\mathbb{R}^{2n^2}$. Here a subspace is identified with its Hermitian orthogonal projection matrix $AA^*$, where the columns of $A$ form an orthonormal basis and $A^*$ denotes the conjugate transpose. The image is again contained in the sphere of radius $\sqrt{k}$, and the action $P\mapsto QPQ^*$ of $\mathrm{U}(n)$ is orthogonal on the underlying real matrix space and transitive on the image. These spaces have real dimension $2k(n-k)$. Here too, we could reduce the dimension of the ambient space to $n(n+1)$, using that the matrices are Hermitian.

The real and complex projective spaces are the special cases
\begin{align}
\mathbb{RP}^{n-1}&\simeq\mathbb{G}(1,n)\simeq\mathrm{O}(n)/\big(\mathrm{O}(1)\times\mathrm{O}(n-1)\big),\\
\mathbb{CP}^{n-1}&\simeq\mathbb{G}_{\mathbb{C}}(1,n)\simeq\mathrm{U}(n)/\big(\mathrm{U}(1)\times\mathrm{U}(n-1)\big).
\end{align}
Their embeddings are therefore given by rank-one orthogonal projection matrices.

For the realization of Grassmannians as spaces of orthogonal projection matrices, see \cite{MacS85}. 
More specifically, for their dimensions, the orthogonal group action underlying their quotient descriptions and extrinsic homogeneity
see \S3.5, \S4 and particularly equation (4.10) respectively.
The corresponding complex projector realization can be found in \S5, equation (5.2), and the dimension formula is in \S5.3. The unitary group action is discussed in the final paragraph of \S5. See \cite{EtaL26} for explicit constants in the upper bounds for logarithmic and Riesz energies of $\mathbb{G}(2,n)$.

\subsection{Quaternionic Projective Spaces}

The quaternionic projective spaces have quotient description
\begin{align}
\mathbb{HP}^n\simeq\mathrm{Sp}(n+1)/\big(\mathrm{Sp}(n)\times\mathrm{Sp}(1)\big).
\end{align}
An element of $\mathbb{HP}^n$ can be identified with the orthogonal projector onto a one-dimensional quaternionic subspace of $\mathbb{H}^{n+1}$. These projectors are $(n+1)\times(n+1)$ Hermitian quaternionic matrices. The ambient space of Hermitian quaternionic matrices has real dimension $2n(n+1)+n+1$ and is equipped with the Frobenius norm. Choosing orthonormal real coordinates on this space gives the embedding
\begin{align}
A:\mathbb{HP}^n\rightarrow\mathbb{R}^{2n(n+1)+n+1}.
\end{align}
The group $\mathrm{Sp}(n+1)$ acts transitively on the projectors by $P\mapsto QPQ^*$ and preserves the Frobenius norm, so the image is extrinsically homogeneous. These spaces have real dimension $4n$. 

{For the quotient description, see \cite{Wol07}*{pg. 28}. For the realization of quaternionic projective spaces as Hermitian projection matrices, including the Euclidean embedding and its geometric properties, see \cite{AndDGMS23}*{Section 2.1}}

\subsection{Cayley Plane}
{The Octonion projective plane, also known as the Cayley plane,}
{ can be realized as the quotient
\begin{equation}
    \mathbb{OP}^2 \simeq F_4/\text{Spin}(9).
\end{equation}
Each element of $\mathbb{OP}^2$ can be identified with $3 \times 3$ Hermitian octonion matrices $\Pi$ satisfying $\Pi^2 = \Pi$ and $\mathrm{Tr}(\Pi) = 1$. The ambient space of Hermitian octonion $3 \times 3$ matrices has real dimension $27$, and $\mathbb{OP}^2$ has real dimension $16$. }

{For the quotient description of the Cayley plane and its realization using Hermitian octonionic projection matrices, see \cite{Bae02}*{Sections 3.4,4.2} and \cite{Fre53}. See also the erratum \cite{Bae05}.}

The Cayley plane and the other projective spaces, as well as the spheres, are all the so--called (compact, connected) $2$--point homogeneous spaces \cite{Wan52}.

\subsection{Stiefel Manifolds}

For $\mathbb{F}\in\{\mathbb{R},\mathbb{C},\mathbb{H}\}$ and $1\leq k\leq n$, the Stiefel manifolds are the sets of all orthonormal $k$-frames,
\begin{align}
V_k(\mathbb{F}^n)=\big\{A\in\mathbb{F}^{n\times k}:A^*A=I_k\big\}.
\end{align}
Their quotient descriptions are
\begin{align}
V_k(\mathbb{R}^n)&\simeq\mathrm{O}(n)/\mathrm{O}(n-k),\\
V_k(\mathbb{C}^n)&\simeq\mathrm{U}(n)/\mathrm{U}(n-k),\\
V_k(\mathbb{H}^n)&\simeq\mathrm{Sp}(n)/\mathrm{Sp}(n-k),
\end{align}
where the denominator is understood to be the trivial group when $k=n$. Left multiplication by $\mathrm{O}(n)$, $\mathrm{U}(n)$, or $\mathrm{Sp}(n)$, respectively, preserves the Frobenius norm and acts transitively on the corresponding Stiefel manifold. Thus, these embeddings are equivariant and their images are extrinsically homogeneous.

The real dimensions of these spaces are
\begin{align}
\dim V_k(\mathbb{R}^n)&=nk-\frac{k(k+1)}{2},\\
\dim V_k(\mathbb{C}^n)&=2nk-k^2,\\
\dim V_k(\mathbb{H}^n)&=4nk-k(2k-1).
\end{align}
Note that $V_1(\mathbb{F}^n)=\mathbb{S}^{n\dim_{\mathbb{R}}(\mathbb{F})-1}$. For $n\geq2$, we also have
\begin{align}
V_{n-1}(\mathbb{R}^n)&\simeq\mathrm{SO}(n),\qquad
V_{n-1}(\mathbb{C}^n)\simeq\mathrm{SU}(n),\\
V_n(\mathbb{R}^n)&=\mathrm{O}(n),\qquad
V_n(\mathbb{C}^n)=\mathrm{U}(n),\qquad
V_n(\mathbb{H}^n)=\mathrm{Sp}(n).
\end{align}

For the real, complex, and quaternionic Stiefel manifolds and their homogeneous-space descriptions, see \cite{Jam77}*{Section 2}.

{\subsection{The set of unitary and symmetric matrices}
Let $\mathcal U_s$ be the set of complex $n\times n$ matrices which are simultaneously unitary and symmetric, that is, $U\in\mathbb C^{n\times n}$ belongs in $\mathcal U_s$ if and only if $UU^*=\mathrm{Id}_n$ and $U=U^T$. These matrices have been studied by the linear algebra community and also in some applied--oriented works, see \cites{Dys62,Mat69,Poz11}. Its manifold structure is described in \cites{SanSJGB26,SanBJSG26}, showing that it is an homogeneous manifold isomorphic to $U(n)/O(n)$. It is thus a homogeneous Riemannian manifold of dimension $\frac{n^2+n}{2}$ naturally embedded in $U(n)$ and hence in $\mathbb C^{n\times n}\equiv \mathbb R^{2n^2}$.}

\bigskip

\setlength{\parindent}{0pt}

\bibliography{bibliography2}

\end{document}